%% file: main_online.tex
\documentclass{article}

\usepackage[noadjust]{cite}

\usepackage{amsmath,amssymb,amsfonts, amsthm}
\usepackage{nccmath,mathtools}
\usepackage{geometry}

\usepackage{enumitem}
\setlist{topsep=1pt,itemsep=0pt,labelwidth=8pt,labelsep=5pt,leftmargin=16pt}
\usepackage{graphicx}
\usepackage{textcomp}
\usepackage{xcolor}
\newcommand{\AlgFullname}{Zeroth-Order Accelerated Incremental Variance Reduction}
\newcommand{\AlgAbbrv}{ZO-AIVR}

\usepackage[ruled]{algorithm2e}
\usepackage{setspace}

\DeclareMathOperator*{\argmin}{arg\,min}

\DeclarePairedDelimiterX\Econd[2]{[}{]}{#1 \mkern2mu\delimsize\vert\mkern2mu #2}

\newtheorem{lemma}{Lemma}
\newtheorem{theorem}{Theorem}
\newtheorem{corollary}{Corollary}

\theoremstyle{definition}
\newtheorem{assumption}{Assumption}

\theoremstyle{remark}
\newtheorem{remark}{Remark}

\allowdisplaybreaks

\title{\LARGE \bf
\AlgAbbrv{}: \AlgFullname{} for Composite Finite-Sum Optimization
}

\author{Silan Zhang and Yujie Tang%
\thanks{This work was supported by the National Natural Science Foundation of China through grant 72301008.
S. Zhang and Y. Tang are with the School of Advanced Manufacturing and Robotics, Peking University, Beijing, China.
        Email: {\tt\small zhangsilan@stu.pku.edu.cn}, {\tt\small yujietang@pku.edu.cn}}%
}

\date{}

\begin{document}

\maketitle

\begin{abstract}
We propose \AlgFullname{} (\AlgAbbrv{}) for composite zeroth-order finite-sum optimization with smooth convex losses and a possibly nonsmooth, strongly convex regularizer.
The method combines Katyusha-type acceleration with two-fold variance reduction to control both component-sampling and random-direction variance, using a hybrid directional–coordinate estimator and loopless component-reference updates.
After initialization, it refreshes at most one component reference per iteration and requires only a constant number of function evaluations in expectation when using a single sampled pair.
With an appropriate smoothing radius, the query complexity, including initialization, is $\tilde{\mathcal{O}}\!\left(d\left(n+\sqrt{n\bar L/\mu}\right)\log(1/\epsilon)\right)$,
recovering accelerated dependence on conditioning up to a dimension factor. Experiments on handwritten-digit and EEG classification problems demonstrate improved query efficiency over the tested zeroth-order baselines.
\end{abstract}

\input{sections/introduction}
\input{sections/problem_formulation}
\input{sections/algorithm}

\input{sections/convergence_results}
\input{sections/convergence_analysis}
\input{sections/numerical_experiments}

\bibliographystyle{IEEEtran}
\bibliography{IEEEabrv,Katyusha}

\appendix
\input{appendices/technical_proofs}

\end{document}

%% file: sections/introduction.tex
\section{Introduction}
\label{section:introduction}

We consider the composite finite-sum optimization problem
\begin{equation}
\label{eq:intro_formulation}
    \min_{x\in\mathbb{R}^d}
    F(x)\coloneqq \frac{1}{n}\sum_{i=1}^n f_i(x)+\psi(x),
\end{equation}
where each component function $f_i$ is smooth and convex, while $\psi$ is a
possibly nonsmooth convex regularizer with an efficiently computable proximal
operator. This formulation is standard in empirical risk minimization and
regularized learning, where each $f_i$ represents the loss associated with one
data sample and $\psi$ encodes structure such as sparsity or a convex
constraint~\cite{defazio2014saga,allen2018katyusha,huang2019faster}.

This paper focuses on the setting in which derivatives of the component
functions are unavailable and an algorithm may access $f_i$ only through
function evaluations. Such zeroth-order information arises naturally when an
objective is produced by a simulation, a physical experiment, or a proprietary
black-box system. Representative applications include hyperparameter tuning,
black-box attacks on machine-learning models, and model-free policy
optimization~\cite{snoek_practical_2012,chen_zoo_2017,ren_lqr_2021,JMLR:v21:19-198}.
Signal-processing and machine-learning applications of zeroth-order methods are
surveyed in~\cite{liu2020primer}.

A common approach is to replace an unavailable gradient by a finite-difference
estimator constructed from a small number of function values. A random
two-point estimator has constant query cost per sampled direction and is
therefore attractive in high dimensions
\cite{nesterov_random_2017,duchi2015optimal,pmlr-v202-ren23b}. Its variance,
however, scales with the dimension and the squared gradient norm; in
particular, it is generally of order
$d\|\nabla f_i(x)\|^2$ as the smoothing radius tends to zero
\cite{nesterov_random_2017,pmlr-v202-ren23b}. This issue is particularly
important for the composite finite-sum
problem~\eqref{eq:intro_formulation}. Even at a minimizer $x^\ast$,
the individual gradients $\nabla f_i(x^\ast)$ need not be zero because of
heterogeneity among the component functions. Moreover, when $\psi$ is
nonsmooth, the smooth part itself may satisfy $\nabla f(x^\ast)\neq 0$; the
first-order optimality condition only requires
$0\in\nabla f(x^\ast)+\partial\psi(x^\ast)$. Consequently, neither random
direction sampling nor component sampling automatically becomes noise-free
near the optimum.

For first-order finite-sum optimization, variance-reduction methods such as
SVRG and SAGA eliminate persistent component-sampling noise and attain linear
convergence in strongly convex settings
\cite{johnson2013accelerating,defazio2014saga}. Katyusha further combines
variance reduction with a carefully designed momentum mechanism and attains
the optimal first-order complexity
$\mathcal{O}((n+\sqrt{nL/\mu})\log(1/\epsilon))$
\cite{allen2018katyusha}. Its loopless variant replaces epoch boundaries by a
randomized refresh while retaining the same convergence properties
\cite{kovalev2020don}.

Zeroth-order variance-reduction methods seek to recover these benefits using
only function evaluations. ZO--SVRG and subsequent refinements adapt
control-variate estimators to smooth finite sums
\cite{liu2018zosvrg,ji2019improved}, while proximal variants incorporate
nonsmooth regularization~\cite{huang2019faster}. In the zeroth-order setting,
however, reducing component-sampling noise alone does not necessarily remove
the random-direction variance discussed above. Recent methods such as ZPDVR
and ZIVR address both sources of randomness and establish linear convergence
for strongly convex composite finite sums
\cite{di2024zpdvr,zhang2026zivr}. Their query-complexity bounds nevertheless
retain a term proportional to the condition number $L/\mu$, leaving room for
the improved dependence offered by acceleration.

Several works have extended acceleration techniques to zeroth-order optimization under different structural assumptions.
ZO--Varag achieves accelerated rates for smooth convex finite sums, but its analysis
does not cover a nonsmooth regularizer and its reference estimate requires
$\mathcal{O}(nd)$ evaluations at the start of every epoch
\cite{chen2020accelerateddfo}. ZO--L--Katyusha establishes accelerated linear
convergence for composite objectives, but treats the smooth objective as a
single function rather than exploiting its finite-sum structure
\cite{zhang2024zokat}. Applying it directly to~\eqref{eq:intro_formulation}
therefore requires evaluating all $n$ components for each query of the smooth
objective. These results leave a gap in accelerated zeroth-order methods that
combine proximal handling of nonsmooth regularization with the favorable
dependence on both sample size and conditioning available for first-order
finite sums.

Closing this gap requires controlling component-sampling noise,
random-direction variance, and finite-difference bias within an accelerated
proximal iteration. At the same time, repeatedly reconstructing reference
estimates from all components can undermine the computational advantage of
stochastic updates. In the first-order setting, Zhou et al.~\cite{zhou2019ssnm}
accelerate SAGA using sampled negative momentum (SSNM). SSNM couples the
current iterate to the sampled component's reference point and updates one
entry of its gradient table at each iteration.
This motivates an accelerated method that uses component
memory to reduce both sources of variance, refreshes that memory
incrementally, and retains a small expected query cost per iteration.

\subsection{Main Contributions}

We develop \AlgFullname{} (\AlgAbbrv{}) for strongly convex
composite finite-sum optimization. The method combines a Katyusha-type coupling
with a hybrid zeroth-order control variate and an incrementally refreshed
component memory. Our main contributions are as follows.

\begin{enumerate}
    \item
      We propose a proximal accelerated zeroth-order method that combines SAGA-style incremental memory updates, a zeroth-order control variate, and Katyusha-type negative momentum.
      For each component, the method stores a reference point and its coordinate finite-difference estimate.
      Negative momentum couples the iterates with these references, while fresh random directional differences for sampled components are combined with the stored estimates to drive the proximal update.
      A loopless randomized rule refreshes at most one component reference and its estimate per iteration, avoiding full-component gradient-estimation phases after initialization.

    \item With proper choices of parameters, we establish an oracle complexity of
    \[
    \tilde{\mathcal{O}}\!\left(d\left(n+\sqrt{n\bar L/\mu}\right)\log(1/\epsilon)\right)
    \]
    to obtain an output $w$ satisfying
    $\mathbb{E}[F(w)-F^\ast]\leq\epsilon$, while requiring only a constant expected number of function evaluations per iteration after initialization.
     Here $\bar L=n^{-1}\sum_{i=1}^n L_i$ is the average component smoothness constant.
    This oracle complexity matches accelerated first-order finite-sum methods up to an $\mathcal{O}(d)$ dimension factor arising from zeroth-order estimation.
\end{enumerate}

\subsection{Related Work}

\paragraph{Zeroth-order optimization.}
Classical work on oracle complexity laid the information-theoretic
foundations of derivative-free optimization~\cite{nemirovskij1983problem}.
For smooth, unconstrained convex problems, Nesterov and
Spokoiny~\cite{nesterov_random_2017} combined a two-point gradient
estimator with both gradient descent and Nesterov's accelerated gradient
method. Similar estimators have been adapted to stochastic and nonconvex
settings~\cite{duchi2015optimal,shamir2017optimal,ghadimi2013stochastic}.
Flaxman et al.~\cite{flaxman2005online} proposed a one-point gradient
estimator, and Zhang et al.~\cite{zhang2022new} later developed a
one-point estimator using residual feedback. Zeroth-order methods have
also been studied for weakly convex
problems~\cite{kungurtsev2021zeroth,pougkakiotis2023zeroth}.

\paragraph{Variance reduction and acceleration.}
For first-order finite sums, SAG, SAGA, and SVRG reduce component-sampling noise
by storing component information or periodically constructing a reference
gradient
\cite{schmidt2017minimizing,defazio2014saga,johnson2013accelerating}. SARAH uses
a recursive estimator instead~\cite{nguyen2017sarah}. Acceleration was later
incorporated into variance-reduced proximal methods, notably Katyusha and
accelerated SVRG variants~\cite{allen2018katyusha,shang2018asvrg}. Loopless
reformulations replace deterministic epoch boundaries by randomized refreshes
and often lead to simpler algorithms and analyses~\cite{kovalev2020don}.
Like SSNM~\cite{zhou2019ssnm}, our method uses component-specific
reference points for negative momentum, but
must additionally control the bias and directional variance created by the
zeroth-order oracle.

\paragraph{Zeroth-order variance reduction and acceleration.}
Liu et al.~\cite{liu2018zosvrg} introduced ZO--SVRG for smooth nonconvex
finite sums. Their convergence bound for the two-point estimator includes
an $\mathcal{O}(1/b)$ error term, where $b$ is the mini-batch size.
Ji et al.~\cite{ji2019improved} subsequently combined coordinate-wise reference
gradients with random-direction corrections in ZO--SVRG-Coord-Rand and also
developed a coordinate version of SPIDER. Chen
et al.~\cite{chen2020accelerateddfo} proposed ZO--Varag, achieving accelerated
rates for smooth convex and strongly convex finite sums. Its analysis does
not cover nonsmooth regularization, and each epoch requires a full
coordinate-wise reference estimate costing $\mathcal{O}(nd)$ queries. Gu et
al.~\cite{gu2021blackbox} later gave stagewise black-box reductions for
ZO--SVRG, ZO--SAGA, and ZO--Varag in convex and nonconvex regimes.

\paragraph{Composite zeroth-order finite-sum optimization.}
Huang et al.~\cite{huang2019faster} developed the proximal variance-reduced
methods ZO--ProxSVRG and ZO--ProxSAGA for nonconvex nonsmooth finite sums,
obtaining an $\mathcal{O}(1/T)$ stationarity rate but not an accelerated linear rate.
Other proximal zeroth-order methods cover stochastic weakly convex objectives
without exploiting a finite-sum structure
\cite{pougkakiotis2023zeroth,kungurtsev2021zeroth,liu2024inexact}. Closest to
our setting, ZPDVR~\cite{di2024zpdvr} reduces both component-sampling and
random-direction variance and obtains
$\mathcal{O}(d(n+L/\mu)\log(1/\epsilon))$ queries with $\mathcal{O}(1)$ stochastic zeroth-order
calls per iteration in expectation. The recent ZIVR framework
\cite{zhang2026zivr} achieves
$\tilde{\mathcal{O}}(d(n+L/\mu)\log(1/\epsilon))$ query complexity using a fully incremental
directional memory. In contrast, the present method couples a
loopless component memory and a hybrid directional/coordinate estimator with
Katyusha-type acceleration, improving the condition-number dependence from
$L/\mu$ to $\sqrt{n\bar L/\mu}$ in the strongly convex composite setting.

\subsection{Notation}

Throughout this paper, we denote the standard inner product in $\mathbb{R}^n$ by $\langle x,y\rangle= x^T y$, and denote the Euclidean norm by $\|x\| = \sqrt{x^T x}$. We use $e_i$ to denote the vector that has only one non-zero entry $1$ at its $i$-th coordinate, and use $I_d$ to denote the $d\times d$ identity matrix. The unit sphere in $\mathbb{R}^d$ will be denoted by $\mathbb{S}_d\coloneqq \{x\in\mathbb{R}^d: \|x\|=1\}$. For any set $\mathcal{S}$, $|\mathcal{S}|$ denotes its cardinality.

We use $\mathcal{O}$ for asymptotic upper bounds and
$\tilde{\mathcal{O}}$ to suppress logarithmic factors in the problem
parameters and initialization. In complexity bounds, the factor
$\log(1/\epsilon)$ is kept explicit.

%% file: sections/problem_formulation.tex
\section{Problem Formulation}
We consider the composite optimization problem
\begin{equation}\label{eq:formulation}
  \min_{x\in \mathbb{R}^d}\ F(x)\stackrel{\mathrm{def}}{=} f(x)+\psi(x),
\end{equation}
where
\begin{equation*}
  f(x) \coloneqq \frac{1}{n} \sum_{i=1}^{n} f_i(x).
\end{equation*}
For each $i\in[n]$, define the composite component objective
$F_i(x)\coloneqq f_i(x)+\psi(x)$, so that
$F(x)=n^{-1}\sum_{i=1}^n F_i(x)$.
Each $f_i\colon\mathbb{R}^d\to\mathbb{R}$ is convex and differentiable,
and $\psi\colon\mathbb{R}^d\to\mathbb{R}\cup\{+\infty\}$ is convex and
lower semicontinuous but possibly nonsmooth.

In regularized empirical risk minimization~\cite{defazio2014saga}, each
$f_i$ represents the loss on one training sample. The same finite-sum
structure arises in sparse signal recovery with elastic net
regularization~\cite{shen2016stability} and in low-rank matrix
completion~\cite{sun2012calibrated}, where each $f_i$ measures the
squared error for one linear measurement or one observed matrix entry,
respectively.

We make two assumptions about the information available to the algorithm.
\begin{itemize}
\item We can access each $f_i$ only through a zeroth-order oracle that
returns $f_i(x)$ for any query point $x\in\mathbb{R}^d$.
\item For any $\eta>0$, we can efficiently evaluate the proximal operator
\[
\operatorname{prox}_{\eta\psi}(x) \coloneqq
\argmin_{y\in\mathbb{R}^d}\left\{
\frac{1}{2}\|x-y\|^2 + \eta\psi(y)
\right\}.
\]
\end{itemize}
The first assumption models the black-box settings discussed in
Section~\ref{section:introduction}. The second is standard in composite
optimization~\cite{huang2019faster,pougkakiotis2023zeroth} and allows us
to handle nonsmooth regularizers. For example, consider the indicator
function of a nonempty closed convex set $\mathcal{X}\subseteq\mathbb{R}^d$,
\[
\psi(x) = I_{\mathcal{X}}(x) = \begin{cases}
0, & \text{if}\ x\in\mathcal{X}, \\
+\infty, & \text{otherwise}.
\end{cases}
\]
In this case, problem~\eqref{eq:formulation} reduces to
$\min_{x\in\mathcal{X}} f(x)$, and the proximal operator is the Euclidean
projection onto $\mathcal{X}$.

Our convergence analysis requires the following assumptions, including
strong convexity of the regularizer.
\begin{assumption}\label{ass:main}
    \begin{enumerate}
        \item
         Each $f_i$ is $L$-smooth on $\mathbb{R}^d$ for some $L>0$, i.e.,
      \[
        \|\nabla f_i(x)-\nabla f_i(y)\|\leq L\|x-y\|,\qquad\forall x,y\in\mathbb{R}^d,\quad \forall i \in \{1, 2, \ldots, n\}.
      \]
\item Each $f_{i}$ is convex, i.e., for all $x, y \in \mathbb{R}^d$,
  \begin{equation*}
  f_i(x)  \geq f_i(y)+\langle\nabla f_i(y),x-y\rangle.
  \end{equation*}
\item The regularizer $\psi$ is $\mu$-strongly convex for some $\mu>0$,
  i.e., for all $x,y\in\mathbb{R}^d$,
  \begin{equation*}
  \psi(x)  \geq \psi(y)+\langle v,x-y\rangle+\frac{\mu}{2}\|x-y\|^2,
  \end{equation*}
    where $v$ is any subgradient of $\psi$ at $y$.
  \end{enumerate}
\end{assumption}

Under Assumption~\ref{ass:main}, we denote the unique minimizer
of~\eqref{eq:formulation} by $x^\ast$ and its optimal value by
$F^\ast\coloneqq F(x^\ast)$.

%% file: sections/algorithm.tex
\section{Our Algorithm}
\label{section:algorithm_design}

In this section, we present \AlgAbbrv{}, summarized in
Algorithm~\ref{alg:zol_katyusha}. The method combines SAGA-style incremental
memory updates, a zeroth-order control variate, and Katyusha-type
negative momentum. We first construct the zeroth-order estimator and explain
its variance reduction, then describe the accelerated proximal iteration.

For use throughout the algorithm and its analysis, define the filtration
$(\mathcal{F}_k)_{k\geq0}$ by
\[
\mathcal{F}_k\coloneqq
\sigma\!\left((i_b^t,u_b^t)_{b=1}^B,i_t,\xi_t:\ 0\leq t<k\right),
\]
where the random draws are those in Algorithm~\ref{alg:zol_katyusha}.
Thus $\mathcal{F}_k$ contains the algorithmic history before iteration $k$,
and $\mathcal{F}_0=\{\varnothing,\Omega\}$ because initialization is
deterministic. In particular, $x^k$, $z_i^k$, $\phi_i^k$, $y_i^k$, and the
cached coordinate estimates are $\mathcal{F}_k$-measurable.

For each $i\in[n]$, let $L_i>0$ be a smoothness constant of $f_i$ (under the
common smoothness assumption above, one may simply take $L_i=L$), and define
\[
\bar L\coloneqq \frac{1}{n}\sum_{i=1}^n L_i,
\qquad
p_i\coloneqq \frac{L_i}{n\bar L}.
\]
We use $\mathcal{D}$ to denote the distribution on $[n]$ that assigns
probability $p_i$ to component $i$. This importance sampling gives more weight
to components with larger smoothness constants, while the factor $1/(np_i)$
in the estimator corrects for the nonuniform sampling.

\begin{algorithm}[!tbh]
\DontPrintSemicolon
\SetAlgoLined
\LinesNumbered
\SetKwInput{KwParam}{Parameters}
\SetKwInput{KwInit}{Initialization}
\KwParam{Batch size $B\in\mathbb{N}$; $\theta \in (0, \frac{1}{2}]$, $M\geq\max\{1/2,4d/B\}$; smoothing radius $\beta>0$; probability $p \in (0,1]$}
\KwInit{$\eta=1/(3M\theta\bar L)$; deterministic $x^0\in\operatorname{dom}\psi$; $z_i^0=\phi_i^0=x^0$ for every $i\in[n]$. Compute and cache all $\widehat\nabla f_i(\phi_i^0)$ and their average.}
\For{$k=0,1,2,\ldots$}{
Draw $B$ independent pairs $(i_b^k,u_b^k)\sim\mathcal{D}\times\mathcal{U}(\mathbb{S}_d)$, independently of $\mathcal{F}_k$\;
\vspace{3pt}
$\displaystyle y_i^k=\theta x^k+\mfrac12\phi_i^k+(\mfrac12-\theta)z_i^k,\quad i\in[n]$\;
\vspace{3pt}

$\displaystyle g^k=\frac1B\sum_{b=1}^B\frac{1}{np_{i_b^k}}
\left(\widehat\nabla_{u_b^k}f_{i_b^k}(y_{i_b^k}^k)
-d\langle\widehat\nabla f_{i_b^k}(\phi_{i_b^k}^k),u_b^k\rangle u_b^k\right)
+\frac1n\sum_{i=1}^n\widehat\nabla f_i(\phi_i^k)$\;
\vspace{3pt}
\vspace{3pt}
$\displaystyle x^{k+1}=\operatorname{prox}_{\eta\psi}(x^k-\eta g^k)$\;
\vspace{3pt}

$z_i^{k+1}=y_i^k+\theta(x^{k+1}-x^k),\quad i\in[n]$\;
\vspace{3pt}

Draw $i_k\sim\mathcal{U}([n])$ and $\xi_k\sim\operatorname{Bernoulli}(p)$\;
\vspace{3pt}

$\phi_{i_{k}}^{k+1} =
            \begin{cases}
                z_{i_{k}}^{k}, & \text{if }\xi_k=1\\
                \phi_{i_{k}}^{k}, & \text{if }\xi_k=0
            \end{cases}$\;
\vspace{3pt}
$\phi_i^{k+1}=\phi_i^k,\quad i\ne i_k$\;
If $\xi_k=1$, recompute the coordinate estimate for component $i_k$ and update its cached value and the cached average\;
}
\caption{\AlgAbbrv{}}\label{alg:zol_katyusha}
\end{algorithm}
\subsection{Variance-reduced zeroth-order estimator}
\label{subsection:estimator_design}

Our estimator combines inexpensive random directional differences with stored
coordinate estimates. For a smoothing radius $\beta>0$ and a direction
$u\in\mathbb{S}_d$, define the two-point estimator
\[
\widehat{\nabla}_{u}f_i(x)
\coloneqq
d\frac{f_i(x+\beta u)-f_i(x)}{\beta}u,
\]
and the coordinate finite-difference estimator
\[
\widehat{\nabla}f_i(x)
\coloneqq
\sum_{j=1}^d
\frac{f_i(x+\beta e_j)-f_i(x)}{\beta}e_j
=\frac{1}{d}\sum_{j=1}^d\widehat{\nabla}_{e_j}f_i(x).
\]
The directional estimator uses two function evaluations and has sampling
variance, while the coordinate estimator uses $d+1$ evaluations and is
deterministic. We cache each component's coordinate estimate
$\widehat{\nabla}f_i(\phi_i^k)$ at its reference $\phi_i^k$ and maintain the
average $n^{-1}\sum_{i=1}^{n}\widehat{\nabla}f_i(\phi_i^k)$. Each SAGA-style
refresh~\cite{defazio2014saga} recomputes all coordinate differences for one
component and updates the average. Between refreshes, $\phi_i^k$ serves as an
SVRG-like snapshot~\cite{johnson2013accelerating}. We project its cached
estimate along each sampled direction as in
ZO--L--Katyusha~\cite{zhang2024zokat}.

Let $y_i^k$ denote the coupled query point for component $i$.
At iteration $k$, draw $B\geq1$ independent pairs
$(i_b^k,u_b^k)$ from
$\mathcal{D}\times\mathcal{U}(\mathbb{S}_d)$, independently of
$\mathcal{F}_k$, and form
\[
g^k=\frac1n\sum_{i=1}^n\widehat{\nabla}f_i(\phi_i^k)
+\frac1B\sum_{b=1}^B\frac{1}{np_{i_b^k}}
\left(
\widehat{\nabla}_{u_b^k}f_{i_b^k}(y_{i_b^k}^k)
-d\bigl\langle\widehat{\nabla}f_{i_b^k}(\phi_{i_b^k}^k),u_b^k\bigr\rangle u_b^k
\right).
\]
Each pair uses a fresh component sample and an independent direction, and
component indices are sampled with replacement. The estimator follows the
control-variate construction common to SAGA and
SVRG~\cite{defazio2014saga,johnson2013accelerating}. We add to the stored
average an importance-weighted correction formed by subtracting the scaled
projection of the cached coordinate estimate from the fresh directional
estimate for each sampled pair. The correction requires no new function
evaluations at the reference points.

Since $\mathbb{E}_u[d uu^{\mathsf T}]=I_d$, the projected reference terms
cancel the stored average in conditional expectation, giving
\[
\mathbb{E}\Econd{g^k}{\mathcal{F}_k}
=\frac1n\sum_{i=1}^n
\mathbb{E}_u[\widehat{\nabla}_u f_i(y_i^k)].
\]
Thus $g^k$ estimates $n^{-1}\sum_{i=1}^{n}\nabla f_i(y_i^k)$ up to finite-difference
bias. Ignoring finite-difference errors, each correction depends on the
gradient difference $\nabla f_i(y_i^k)-\nabla f_i(\phi_i^k)$. Consequently, both
component-sampling and random-direction variance are controlled by the
separation between the query points and their references, rather than by the
magnitudes of the component gradients themselves.

Only the $B$ sampled pairs require fresh directional evaluations. The loopless
rule below refreshes at most one coordinate estimate, with probability $p$,
so the expected cost after initialization is at most $2B+p(d+1)$ component
function evaluations per iteration. In particular, $B=1$ and $p=1/d$ give a
constant expected cost, without a full-component gradient-estimation phase.

\subsection{Negative momentum and proximal updates}

The algorithm maintains a shared proximal iterate $x^k$ and, for each
component $i$, an auxiliary iterate $z_i^k$ and a reference point $\phi_i^k$.
Starting from $z_i^0=\phi_i^0=x^0$, it forms
\[
y_i^k
=\theta x^k+\frac{1}{2}\phi_i^k
+\left(\frac{1}{2}-\theta\right)z_i^k.
\]
For $\theta\in(0,1/2]$, this is a convex combination. The pull toward the
stored reference $\phi_i^k$ provides the Katyusha-type negative momentum,
coupling acceleration with the reference used for variance reduction.
Although $y_i^k$ is defined for every component, function evaluations are
needed only at the sampled query points.

Using $g^k$ from Section~\ref{subsection:estimator_design}, the method updates
\[
x^{k+1}=\operatorname{prox}_{\eta\psi}(x^k-\eta g^k); \qquad
z_i^{k+1}=y_i^k+\theta(x^{k+1}-x^k),\quad i\in[n].
\]
The proximal step handles the nonsmooth regularizer $\psi$. Finally, draw
$i_k\sim\mathcal{U}([n])$ and $\xi_k\sim\operatorname{Bernoulli}(p)$. If
$\xi_k=1$, replace $\phi_{i_k}^k$ by $z_{i_k}^k$, recompute its coordinate
estimate, and adjust the cached average; all other references remain
unchanged. This SAGA-style refresh is loopless and updates at most one
component per iteration.

%% file: sections/convergence_results.tex
\section{Convergence Results}
\label{section:convergence_results}

We state the convergence guarantees for Algorithm~\ref{alg:zol_katyusha}
under Assumption~\ref{ass:main}. All expectations are over the sampled pairs
and memory refreshes. Section~\ref{section:convergence_analysis} proves
the convergence guarantees. Define
\begin{gather*}
\mathcal{X}^{k}
\coloneqq \frac{1+\eta\mu}{2\eta}\|x^{k}-x^{\ast}\|^{2}, \qquad
\mathcal{Z}^{k}
\coloneqq \frac{1}{\theta}
\left(\frac{1}{n}\sum_{i=1}^{n}F_i(z_i^k)-F^{\ast}\right), \\
\mathcal{W}^{k}
\coloneqq \frac{(1+\theta)n}{2p\theta}
\left(\frac{1}{n}\sum_{i=1}^{n}F_i(\phi_i^k)-F^{\ast}\right),
\qquad
\Psi^k\coloneqq \mathcal{X}^k+\mathcal{Z}^k+\mathcal{W}^k.
\end{gather*}
The quantities $\mathcal{Z}^k$ and $\mathcal{W}^k$ need not be nonnegative
for each realization. Lemma~\ref{lm:memory_output} establishes their
nonnegativity in expectation and relates them to the reported point $w^k$.

\begin{samepage}
\begin{theorem}\label{theorem:main}
Suppose Assumption~\ref{ass:main} holds and Algorithm~\ref{alg:zol_katyusha}
starts from a deterministic $x^0\in\operatorname{dom}\psi$. Let
\[
B\in\mathbb{N},\qquad 0<\theta\leq\frac12,\qquad
M\geq\max\left\{\frac12,\frac{4d}{B}\right\},\qquad
\eta=\frac{1}{3M\theta\bar L},\qquad 0<p\leq1,\qquad \beta>0.
\]
Define
\begin{equation}\label{eq:rate_constants}
\begin{aligned}
K\coloneqq \frac{\bar L^2}{\mu}+\frac{5\bar Ld^2}{2M\theta}, \qquad
\Delta\coloneqq\min\left\{
\frac{\mu}{2\mu+6\theta M\bar L},\,
\frac{\theta}{2},\,
\frac{p\theta}{n(1+\theta)}\right\}.
\end{aligned}
\end{equation}
Then, for every integer $k\geq0$,
\[
\mathbb{E}[\Psi^k]\leq(1-\Delta)^k\Psi^0+\frac{\beta^2K}{\Delta}.
\]
\end{theorem}
\end{samepage}

\begin{corollary}\label{cor:complexity}
Under the assumptions of Theorem~\ref{theorem:main}, choose
\[
1\leq B\leq d,\qquad M=\frac{4d}{B},\qquad
\theta=\min\left\{\sqrt{\frac{n\mu}{\bar L}},\frac12\right\},
\qquad p=\frac{B}{d}.
\]
For a target accuracy $\epsilon>0$, set
\[
Q\coloneqq\left(1+\frac{\bar L}{\mu}\right)\theta,
\qquad
0<\beta^2\leq\frac{\epsilon\Delta}{2QK}.
\]
The output $w^k=n^{-1}\sum_{i=1}^{n} z_i^k$ satisfies
$\mathbb{E}[F(w^k)-F^\ast]\leq\epsilon$ with iteration complexity and
expected component function query complexity, respectively,
\[
\tilde{\mathcal{O}}\!\left(\frac{d}{B}
\left(n+\sqrt{n\bar L/\mu}\right)\log(1/\epsilon)\right)
\quad\text{and}\quad
\tilde{\mathcal{O}}\!\left(d\left(n+\sqrt{n\bar L/\mu}\right)
\log(1/\epsilon)\right).
\]
The query bound includes initialization, and both bounds are understood as
$\epsilon\downarrow0$.
\end{corollary}

\begin{remark}
The query complexity in Corollary~\ref{cor:complexity} is independent of
the batch size $B\in[1,d]$. In particular, choosing $B=1$ achieves this
bound with only $\mathcal{O}(1)$ expected component function queries per
iteration after initialization. Larger batches trade fewer iterations for
a proportional increase in the expected query cost per iteration.
For the common smoothness choice $L_i=L$, the bound replaces the
$L/\mu$ term in the query complexities of ZIVR and ZPDVR
\cite{zhang2026zivr,di2024zpdvr} by $\sqrt{nL/\mu}$, improving the
dependence on conditioning when $L/\mu$ is large relative to $n$.
ZO--Varag~\cite{chen2020accelerateddfo} attains the same
query-complexity order for smooth $\mu$-strongly convex finite sums.
Our guarantee covers a possibly nonsmooth, strongly convex regularizer,
while incremental refreshes replace ZO--Varag's $\mathcal{O}(nd)$ full
reference computation at each epoch.
Up to logarithmic factors, our query bound is only an $\mathcal{O}(d)$
factor above the accelerated first-order finite-sum complexity of
Katyusha~\cite{allen2018katyusha}.
\end{remark}

%% file: sections/convergence_analysis.tex
\section{Convergence Analysis}
\label{section:convergence_analysis}

We prove the guarantees in Section~\ref{section:convergence_results} by
combining estimator error bounds, descent, and proximal optimality in a
Lyapunov recursion.
Conditional expectations are taken with respect to the filtration
$(\mathcal{F}_k)_{k\geq0}$ defined in Section~\ref{section:algorithm_design}.

For the estimator bounds and the coupling argument, define
\begin{equation}\label{eq:gradient_and_bregman}
\begin{gathered}[b]
\bar g^k\coloneqq\frac1n\sum_{i=1}^n\nabla f_i(y_i^k),\\
D^k\coloneqq\frac1n\sum_{i=1}^n\left(
 f_i(\phi_i^k)-f_i(y_i^k)
 -\langle\nabla f_i(y_i^k),\phi_i^k-y_i^k\rangle\right)\geq0.
\end{gathered}
\end{equation}
The non-negativity of $D^{k}$ follows from convexity of each $f_i$.
Appendix~\ref{app:technical_proofs} contains the proofs of
Lemmas~\ref{variance_bound}--\ref{lm:memory_output}.
The first lemma separates the estimator error controlled by $D^k$ from the
finite-difference residual.

\begin{lemma}\label{variance_bound}
For the independent pairs in Algorithm~\ref{alg:zol_katyusha},
\begin{align}
\|\mathbb{E}\Econd{g^k}{\mathcal{F}_k}-\bar g^k\|^2
&\leq\beta^2\bar L^2,\label{eq:estimator_bias}\\
\mathbb{E}\Econd{\|g^k-\bar g^k\|^2}{\mathcal{F}_k}
&\leq\frac{4d\bar L}{B}D^k+5\beta^2\bar L^2d^2.
\label{eq:estimator_mse}
\end{align}
\end{lemma}

With the estimator error quantified, we next relate the proximal
displacement to the change in the smooth component values.

\begin{lemma}\label{lm:descent}
The iterates satisfy
\begin{equation}\label{eq:lemma3}
\langle g^k,x^k-x^{k+1}\rangle
\leq \frac{\|g^k-\bar g^k\|^2}{2M\bar L\theta}
 +\frac{(M+1)\bar L\theta}{2}\|x^k-x^{k+1}\|^2
+\frac{1}{n\theta}\sum_{i=1}^n
 \bigl(f_i(y_i^k)-f_i(z_i^{k+1})\bigr).
\end{equation}
\end{lemma}

The complementary proximal inequality incorporates the regularizer and
provides the distance terms needed for the Lyapunov recursion.

\begin{lemma}\label{lm:prox_conv}
For $x^{k+1}=\operatorname{prox}_{\eta\psi}(x^k-\eta g^k)$ and any
$u\in\operatorname{dom}\psi$,
\begin{equation*}
\langle g^k,x^{k+1}-u\rangle
\leq -\frac{1}{2\eta}\|x^{k+1}-x^k\|^2
 +\frac{1}{2\eta}\|x^k-u\|^2
-\frac{1+\eta\mu}{2\eta}\|x^{k+1}-u\|^2
 +\psi(u)-\psi(x^{k+1}).
\end{equation*}
\end{lemma}

The final lemma justifies comparing the Lyapunov coefficients in expectation
and links the Lyapunov function to the output objective gap.

\begin{lemma}\label{lm:memory_output}
For every $k\geq0$,
\[
\mathbb{E}[\mathcal{Z}^k]\geq0,\qquad
\mathbb{E}[\mathcal{W}^k]\geq0,
\]
and the output $w^k=n^{-1}\sum_{i=1}^{n} z_i^k$ satisfies
\[
\mathbb{E}[F(w^k)-F^\ast]
\leq\left(1+\frac{\bar L}{\mu}\right)\theta\,
\mathbb{E}[\Psi^k].
\]
\end{lemma}

We now combine these bounds to prove the main contraction. The key is to
cancel the estimator error involving $D^k$ against the convexity gap
generated by the coupling.

\begin{proof}[Proof of Theorem~\ref{theorem:main}]
\begin{samepage}
For each $i\in[n]$, convexity of $f_i$ and the definition of $y_i^k$ give
\begin{align*}
f_i(y_i^k)-f_i(x^\ast)
&\leq\langle\nabla f_i(y_i^k),y_i^k-x^\ast\rangle\\
&=\langle\nabla f_i(y_i^k),x^k-x^\ast\rangle
 +\frac{1-2\theta}{2\theta}
  \langle\nabla f_i(y_i^k),z_i^k-y_i^k\rangle
 +\frac{1}{2\theta}
  \langle\nabla f_i(y_i^k),\phi_i^k-y_i^k\rangle\\
&\leq\langle\nabla f_i(y_i^k),x^k-x^\ast\rangle
 +\frac{1-2\theta}{2\theta}\bigl(f_i(z_i^k)-f_i(y_i^k)\bigr)
 +\frac{1}{2\theta}\bigl(f_i(\phi_i^k)-f_i(y_i^k)\bigr)\\
&\quad-\frac{1}{2\theta}\bigl(f_i(\phi_i^k)-f_i(y_i^k)
 -\langle\nabla f_i(y_i^k),\phi_i^k-y_i^k\rangle\bigr).
\end{align*}
The last inequality uses convexity for the $z_i^k$ term and
$1-2\theta\geq0$; the terms involving $\phi_i^k$ are an exact identity.
\end{samepage}
Summing over $i$, dividing by $n$, and collecting the $f_i(y_i^k)$ terms yields
\begin{align}\label{eq:con_and_split}
  &\quad \frac{1}{n\theta}\sum_{i=1}^{n}\bigl(f_i(y_i^k)-f_i(x^\ast)\bigr)\nonumber\\
        & \leq\langle\bar g^k,x^k-x^\ast\rangle-\frac{D^k}{2\theta}
        +\frac{1-2\theta}{2n\theta}\sum_{i=1}^{n}\bigl(f_i(z_i^k)-f_i(x^\ast)\bigr)
        +\frac{1}{2n\theta}\sum_{i=1}^{n}\bigl(f_i(\phi_i^k)-f_i(x^\ast)\bigr).
\end{align}
We split the gradient term to apply the descent and proximal inequalities.
Since $x^k$ and $\bar g^k$ are $\mathcal{F}_k$-measurable,
\begin{equation*}
\langle\bar g^k,x^k-x^\ast\rangle
=\langle\bar g^k-\mathbb{E}\Econd{g^k}{\mathcal{F}_k},x^k-x^\ast\rangle\\
+\mathbb{E}\Econd{\langle g^k,x^k-x^{k+1}\rangle}{\mathcal{F}_k}
 +\mathbb{E}\Econd{\langle g^k,x^{k+1}-x^\ast\rangle}{\mathcal{F}_k}.
\end{equation*}
Young's inequality and~\eqref{eq:estimator_bias} imply
\[
\langle\bar g^k-\mathbb{E}\Econd{g^k}{\mathcal{F}_k},x^k-x^\ast\rangle
\leq\frac\mu4\|x^k-x^\ast\|^2
 +\frac1\mu\|\bar g^k-\mathbb{E}\Econd{g^k}{\mathcal{F}_k}\|^2
\leq\frac\mu4\|x^k-x^\ast\|^2+\frac{\beta^2\bar L^2}{\mu}.
\]
Substituting this bound and Lemmas~\ref{lm:descent} and~\ref{lm:prox_conv}
(with $u=x^\ast$) into the preceding identity gives
\begin{align}\label{eq:gradient_split_bound}
\langle\bar g^k,x^k-x^\ast\rangle
\leq{}&\left(\frac{(M+1)\bar L\theta}{2}-\frac1{2\eta}\right)
 \mathbb{E}\Econd{\|x^{k+1}-x^k\|^2}{\mathcal{F}_k}
 +\frac{2+\eta\mu}{4\eta}\|x^k-x^\ast\|^2\nonumber\\
&-\mathbb{E}\Econd{\mathcal{X}^{k+1}}{\mathcal{F}_k}
 +\frac{\mathbb{E}\Econd{\|g^k-\bar g^k\|^2}{\mathcal{F}_k}}{2M\bar L\theta}
 +\frac{\beta^2\bar L^2}{\mu}\nonumber\\
&+\psi(x^\ast)-\mathbb{E}\Econd{\psi(x^{k+1})}{\mathcal{F}_k}
+\frac1{n\theta}\sum_{i=1}^{n}
 \bigl(f_i(y_i^k)-\mathbb{E}\Econd{f_i(z_i^{k+1})}{\mathcal{F}_k}\bigr).
\end{align}
The stepsize and $M\geq1/2$ ensure
\[
\frac{(M+1)\bar L\theta}{2}-\frac1{2\eta}
=\frac{(1-2M)\bar L\theta}{2}\leq0.
\]
Moreover,~\eqref{eq:estimator_mse}, $M\geq4d/B$, and $D^k\geq0$ give
\[
\frac{\mathbb{E}\Econd{\|g^k-\bar g^k\|^2}{\mathcal{F}_k}}{2M\bar L\theta}
\leq\frac{2d}{BM\theta}D^k+\frac{5\beta^2\bar Ld^2}{2M\theta}
\leq\frac{D^k}{2\theta}+\frac{5\beta^2\bar Ld^2}{2M\theta}.
\]
Apply the estimator bound in~\eqref{eq:gradient_split_bound} and drop the
nonpositive displacement term. Combining the two terms proportional to
$\beta^2$ using~\eqref{eq:rate_constants} gives
\[
\begin{aligned}
 \langle\bar g^k,x^k-x^\ast\rangle
&\leq \frac{2+\eta\mu}{4\eta}\|x^k-x^\ast\|^2
      -\mathbb{E}\Econd{\mathcal{X}^{k+1}}{\mathcal{F}_k}
      +\frac{D^k}{2\theta}\\
&\quad +\frac{1}{n\theta}\sum_{i=1}^{n}
       \bigl(f_i(y_i^k)-\mathbb{E}\Econd{f_i(z_i^{k+1})}{\mathcal{F}_k}\bigr)
       +\psi(x^\ast)-\mathbb{E}\Econd{\psi(x^{k+1})}{\mathcal{F}_k}+\beta^2K.
\end{aligned}
\]
Substituting this bound into~\eqref{eq:con_and_split} yields
\[
\begin{aligned}
&\quad \frac{1}{n\theta}\sum_{i=1}^{n}\bigl(f_i(y_i^k)-f_i(x^\ast)\bigr)\\
&\leq \frac{2+\eta\mu}{4\eta}\|x^k-x^\ast\|^2
      -\mathbb{E}\Econd{\mathcal{X}^{k+1}}{\mathcal{F}_k}
      +\frac{1}{n\theta}\sum_{i=1}^{n}
       \bigl(f_i(y_i^k)-\mathbb{E}\Econd{f_i(z_i^{k+1})}{\mathcal{F}_k}\bigr)
       \\ &\quad +\frac{1-2\theta}{2n\theta}\sum_{i=1}^{n}\bigl(f_i(z_i^k)-f_i(x^\ast)\bigr)
       +\frac{1}{2n\theta}\sum_{i=1}^{n}\bigl(f_i(\phi_i^k)-f_i(x^\ast)\bigr)
       +\psi(x^\ast)-\mathbb{E}\Econd{\psi(x^{k+1})}{\mathcal{F}_k}+\beta^2K.
\end{aligned}
\]
Rearranging terms and using the definition of $\mathcal{X}^k$ gives
\begin{equation}\label{eq:aft_lm}
\begin{aligned}[b]
&\quad \mathbb{E}\Econd{\mathcal{X}^{k+1}}{\mathcal{F}_k}
+\frac1{n\theta}\sum_{i=1}^{n}
 \bigl(\mathbb{E}\Econd{f_i(z_i^{k+1})}{\mathcal{F}_k}-f_i(x^\ast)\bigr)\\
&\leq \frac{2+\eta\mu}{2+2\eta\mu}\mathcal{X}^k
+\frac{1-2\theta}{2n\theta}\sum_{i=1}^{n}\bigl(f_i(z_i^k)-f_i(x^\ast)\bigr)\\
&\quad +\frac1{2n\theta}\sum_{i=1}^{n}\bigl(f_i(\phi_i^k)-f_i(x^\ast)\bigr)
       +\psi(x^\ast)-\mathbb{E}\Econd{\psi(x^{k+1})}{\mathcal{F}_k}+\beta^2K.
\end{aligned}
\end{equation}
We next incorporate the regularizer to express the bound in terms of the
Lyapunov components.
The update of every accelerated memory point is
\begin{equation}\label{eq:z_rule}
z_i^{k+1}=\theta x^{k+1}+\frac12\phi_i^k+
 \left(\frac12-\theta\right)z_i^k.
\end{equation}
Convexity of $\psi$ and the nonnegative weights in~\eqref{eq:z_rule} imply
\begin{align*}
\psi(z_i^{k+1})
&\leq\theta\psi(x^{k+1})+\frac12\psi(\phi_i^k)
 +\left(\frac12-\theta\right)\psi(z_i^k),\\
-\psi(x^{k+1})
&\leq\frac1{2\theta}\psi(\phi_i^k)
 +\frac{1-2\theta}{2\theta}\psi(z_i^k)
 -\frac1\theta\psi(z_i^{k+1}).
\end{align*}
Average the second inequality over $i$, take conditional expectations given
$\mathcal{F}_k$, and substitute
it into~\eqref{eq:aft_lm}. By the definitions of $\mathcal{Z}^k$ and
$\mathcal{W}^k$, the resulting inequality is
\begin{equation}\label{eq:xz_recursion}
\mathbb{E}\Econd{\mathcal{X}^{k+1}+\mathcal{Z}^{k+1}}{\mathcal{F}_k}
\leq\frac{2+\eta\mu}{2+2\eta\mu}\mathcal{X}^k
 +\left(\frac12-\theta\right)\mathcal{Z}^k
 +\frac{p}{n(1+\theta)}\mathcal{W}^k+\beta^2K.
\end{equation}
To close the recursion, we account for the reference refresh.
Each reference point is replaced by $z_i^k$ with conditional probability
$p/n$. Thus
\[
\mathbb{E}\Econd{F_i(\phi_i^{k+1})}{\mathcal{F}_k}
=\left(1-\frac pn\right)F_i(\phi_i^k)+\frac pn F_i(z_i^k),
\]
and averaging this identity gives
\begin{equation}\label{eq:conditinoal_expectation_w_k+1}
\mathbb{E}\Econd{\mathcal{W}^{k+1}}{\mathcal{F}_k}
=\left(1-\frac pn\right)\mathcal{W}^k
 +\frac{1+\theta}{2}\mathcal{Z}^k.
\end{equation}
Adding~\eqref{eq:conditinoal_expectation_w_k+1}
to~\eqref{eq:xz_recursion} yields
\[
\mathbb{E}\Econd{\Psi^{k+1}}{\mathcal{F}_k}
\leq\frac{2+\eta\mu}{2+2\eta\mu}\mathcal{X}^k
 +\left(1-\frac\theta2\right)\mathcal{Z}^k
 +\left(1-\frac{p\theta}{n(1+\theta)}\right)\mathcal{W}^k+\beta^2K.
\]
Take total expectations before comparing coefficients. Lemma~\ref{lm:memory_output},
$\mathcal{X}^k\geq0$, and
\[
1-\frac{2+\eta\mu}{2+2\eta\mu}
=\frac{\mu}{2\mu+6\theta M\bar L}
\]
then give
\begin{align*}
\mathbb{E}[\Psi^{k+1}]
&\leq\frac{2+\eta\mu}{2+2\eta\mu}\mathbb{E}[\mathcal{X}^k]
 +\left(1-\frac\theta2\right)\mathbb{E}[\mathcal{Z}^k]
 +\left(1-\frac{p\theta}{n(1+\theta)}\right)\mathbb{E}[\mathcal{W}^k]
 +\beta^2K\\
&\leq(1-\Delta)\mathbb{E}[\Psi^k]+\beta^2K.
\end{align*}
Since $0<\Delta<1$, iterating from the deterministic initialization gives,
for $k\geq0$ and with an empty sum when $k=0$,
\[
\mathbb{E}[\Psi^k]
\leq(1-\Delta)^k\Psi^0+\beta^2K\sum_{t=0}^{k-1}(1-\Delta)^t
\leq(1-\Delta)^k\Psi^0+\frac{\beta^2K}{\Delta}.
\]
\end{proof}

The complexity bound follows by controlling the decaying term and the
smoothing residual separately, then counting the function queries required
by each iteration.

\begin{proof}[Proof of Corollary~\ref{cor:complexity}]
The parameter choices satisfy the conditions of Theorem~\ref{theorem:main}.
For $k\geq\lceil\Delta^{-1}\left(1+\log\max\left\{1,\frac{2Q\Psi^0}{\epsilon}\right\}\right)\rceil$,
Lemma~\ref{lm:memory_output}, that theorem, and $1-\Delta\leq e^{-\Delta}$ imply
\begin{align*}
\mathbb{E}[F(w^k)-F^\ast]
&\leq Q\mathbb{E}[\Psi^k]
 \leq Q(1-\Delta)^k\Psi^0+\frac{Q\beta^2K}{\Delta}\\
&\leq Qe^{-\left(1+\log\max\left\{1,\frac{2Q\Psi^0}{\epsilon}\right\}\right)}\Psi^0+\frac\epsilon2
 \leq\frac\epsilon2+\frac\epsilon2=\epsilon.
\end{align*}
The last two inequalities use the choices of $\beta$ and $k$,
respectively. To bound the iteration count, write $\kappa=\bar L/\mu$.
For $\theta=\min\{\sqrt{n/\kappa},1/2\}$,
\[
\theta\kappa\leq\sqrt{n\kappa},\qquad
\frac n\theta\leq2n+\sqrt{n\kappa}.
\]
The first inequality uses $\theta\leq\sqrt{n/\kappa}$. For the second,
$n/\theta=\sqrt{n\kappa}$ when $\kappa\geq4n$ and $n/\theta=2n$
when $\kappa\leq4n$.
Substituting $M=4d/B$ and $p=B/d$ into~\eqref{eq:rate_constants} yields
\begin{align*}
\Delta^{-1}
&=\max\left\{2+\frac{24d\theta\kappa}{B},\,
 \frac2\theta,\,\frac{dn(1+\theta)}{B\theta}\right\}\\
&\leq\frac{26d}{B}\left(n+\sqrt{n\kappa}\right),
\end{align*}
where the last inequality uses the preceding bounds, $\theta\leq1/2$,
$d/B\geq1$, and $n\geq1$.
It remains to translate this iteration bound into query complexity.
Initialization uses at most $n(d+1)$ queries. Each iteration uses at most
$2B$ queries for the sampled pairs and, with probability $p$, at most $d+1$
queries for the refreshed coordinate estimate. The average $w^k$ uses no
additional queries. For each integer $k\geq0$, let $N_k$ denote the total
number of component function queries made during initialization and the
first $k$ iterations. With the refresh indicators $\xi_t$ from
Algorithm~\ref{alg:zol_katyusha},
\[
N_k\leq n(d+1)+2Bk+(d+1)\sum_{t=0}^{k-1}\xi_t,
\]
where the sum is empty for $k=0$. Consequently, for
$k_\epsilon=\lceil\Delta^{-1}\left(1+\log\max\left\{1,\frac{2Q\Psi^0}{\epsilon}\right\}\right)\rceil$,
\begin{align*}
\mathbb{E}[N_{k_\epsilon}]
&\leq n(d+1)+2Bk_\epsilon
 +(d+1)\sum_{t=0}^{k_\epsilon-1}\mathbb{E}[\xi_t]\\
&=n(d+1)+\bigl(2B+p(d+1)\bigr)k_\epsilon\\
&\leq 2nd+4B\left(1+
 \frac{26d}{B}\left(n+\sqrt{n\kappa}\right)\left(1+\log\max\left\{1,\frac{2Q\Psi^0}{\epsilon}\right\}\right)\right).
\end{align*}
The equality uses $\mathbb{E}[\xi_t]=p$, and the last inequality uses
$d\geq1$, $p=B/d$, and the ceiling bound.
For $0<\epsilon\leq e^{-1}$,
\[
1+\log\max\left\{1,\frac{2Q\Psi^0}{\epsilon}\right\}
\leq\left(2+\log(1+2Q\Psi^0)\right)\log(1/\epsilon).
\]
This follows from $\max\{1,2Q\Psi^0/\epsilon\}\leq
(1+2Q\Psi^0)/\epsilon$ and $\log(1/\epsilon)\geq1$.
Thus, the bound on $\Delta^{-1}$ gives
\[
k_\epsilon
=\tilde{\mathcal{O}}\!\left(\frac{d}{B}
\left(n+\sqrt{\frac{n\bar L}{\mu}}\right)\log(1/\epsilon)\right).
\]
Since $B\leq d$ and $n\geq1$, the initialization and ceiling terms are
absorbed into the query bound as $\epsilon\downarrow0$, yielding
\[
\mathbb{E}[N_{k_\epsilon}]
=\tilde{\mathcal{O}}\!\left(d\left(n+\sqrt{\frac{n\bar L}{\mu}}\right)
\log(1/\epsilon)\right).
\]
\end{proof}

%% file: sections/numerical_experiments.tex
\section{Numerical Experiments}
\label{section:numerical_experiments}

We examine the function-query efficiency of \AlgAbbrv{} on two
regularized logistic regression problems, using handwritten digits and EEG eye-state measurements. Both problems have a nonsmooth regularizer.

\subsection{Optimization Problems}
\label{subsec:numerical_problem}

For feature vectors $a_i\in\mathbb R^d$ and binary labels
$y_i\in\{-1,+1\}$, we solve
\begin{equation}
    \label{eq:numerical_logistic}
    \min_{x\in\mathbb R^d}\quad
    F(x)=\frac1n\sum_{i=1}^n
    \log\!\left(1+\exp(-y_i a_i^{\top}x)\right)
    +\lambda_1\|x\|_1+\frac{\lambda_2}{2}\|x\|^2,
\end{equation}
with $\lambda_1=5\times10^{-4}$ and $\lambda_2=10^{-4}$ in both
experiments. The regularizer
$\psi(x)=\lambda_1\|x\|_1+\lambda_2\|x\|^2/2$ is handled by its
proximal operator and provides strong convexity with $\mu=10^{-4}$.
Each logistic loss admits the smoothness bound $L_i=\|a_i\|^2/4$.

\paragraph{Handwritten digits.}
We use the $1797$-sample subset of the UCI Optical Recognition of
Handwritten Digits dataset~\cite{alpaydin1998optdigits}, with labels
$+1$ for digits $0$--$4$ and $-1$ for digits $5$--$9$.
The $64$-dimensional features are divided by $128$ and projected onto the
first $16$ right singular vectors of the uncentered normalized data
matrix. We multiply the first $36$ projected feature vectors by $20$
to introduce unequal component smoothness. The resulting problem has
$n=1797$ and $d=16$.

\paragraph{EEG Eye State.}
The UCI EEG Eye State dataset~\cite{roesler2013eegeyestate} contains
$14980$ observations with $14$ EEG predictors. We assign labels $+1$
to the eye-closed state and $-1$ to the eye-open state. Each predictor
is centered by its column mean and divided by its population standard
deviation. We append a constant intercept and divide the resulting
feature vectors by $\sqrt{15}$, giving $n=14980$ and $d=15$.

\subsection{Comparison Methods and Parameter Choices}
\label{subsec:numerical_protocol}

We compare \AlgAbbrv{} with ZIVR~\cite{zhang2026zivr};
proximal adaptations of ZO--SVRG~\cite{liu2018zosvrg} and ZO--Varag~\cite{chen2020accelerateddfo};
the spherical version of ZO--L--Katyusha~\cite{zhang2024zokat};
a proximal stochastic two-point method (ZO--2Point);
and a deterministic proximal method using full-batch coordinate
differences (ZO--FullBatch).
We adapt ZO--SVRG to the composite setting using coordinate finite
differences and a proximal update.
For ZO--Varag, we include the quadratic regularizer in the smooth
loss and modify its strongly convex variant by adding the $\ell_1$
term to the quadratic update subproblem, yielding a soft-thresholding
step.
the convergence guarantees of the original smooth method do not directly apply to this implementation.
For ZO--L--Katyusha, the empirical average
$f(x)=n^{-1}\sum_{i=1}^n f_i(x)$ serves as a single smooth oracle,
so each evaluation requires $n$ component-function queries.

All methods start from zero and use a fixed finite-difference radius
$\beta=10^{-6}$. For \AlgAbbrv{}, we fix $B=1$ and use the
default refresh probability $p=B/d=1/d$ throughout preliminary runs
and final comparisons.
We conduct 10 independent experiments and
measure the full composite objective gap $F(x)-F_{\mathrm{ref}}$
against a separately computed high-accuracy numerical minimum.

\subsection{Results}
\label{subsec:numerical_results}
\begin{figure}[htbp]
    \centering
    \includegraphics[width=\linewidth]{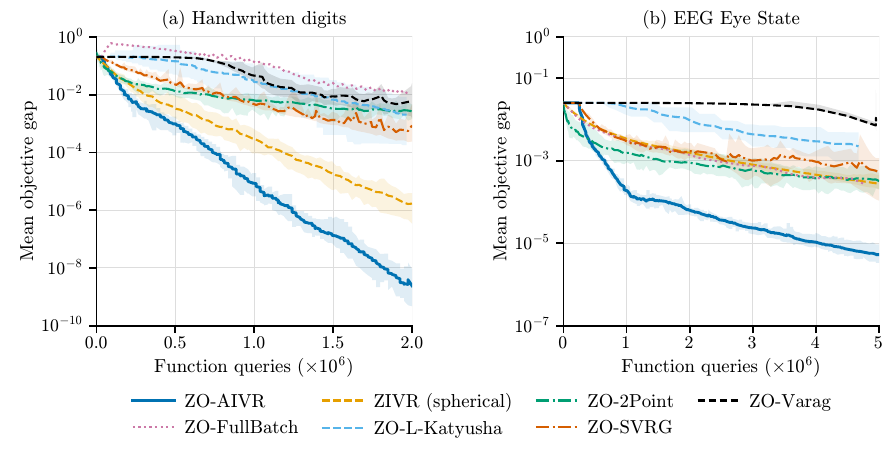}
    \caption{Composite objective gap on (a) transformed handwritten digits and (b) EEG Eye State. At each query count, curves show the arithmetic mean over ten independent runs, and shaded bands span their smallest and largest gaps.}
    \label{fig:numerical_digits_eeg_gap}
    \label{fig:numerical_digits_gap}
\end{figure}

Figure~\ref{fig:numerical_digits_eeg_gap} shows that \AlgAbbrv{}
attains the smallest objective gap on both problems.
Its trajectories indicate approximately linear convergence.
ZIVR exhibits similar convergence behavior but progresses more slowly,
suggesting that acceleration contributes to the faster convergence of our algorithm.
ZO--2Point improves rapidly at first and then slows markedly,
possibly because of the diminishing stepsize used to control the non-vanishing variance.
ZO--FullBatch avoids sampling noise, but its $O(nd)$ full-batch
coordinate computations limit the number of updates within the query budget.
ZO--SVRG and ZO--Varag incur the same cost at each reference refresh,
which may also slow their progress.
Their slower progress may also reflect the proximal modifications
needed to apply these smooth methods to our composite problems.
Its advantage over the accelerated ZO--L--Katyusha further suggests
that exploiting the finite-sum structure through component-wise
variance reduction and reference updates improves query efficiency
on these problems.

%% file: appendices/technical_proofs.tex
\section{Technical Proofs}\label{app:technical_proofs}
For a unit vector $u$, write
\[
\nabla_u f_i(x)\coloneqq d\langle\nabla f_i(x),u\rangle u,
\qquad
\widehat\nabla_u f_i(x)\coloneqq
 d\frac{f_i(x+\beta u)-f_i(x)}{\beta}u.
\]
The coordinate estimate $\widehat\nabla f_i$ is the one defined in
Section~\ref{section:algorithm_design}.

\begin{lemma}\label{lm:finite_difference_errors}
For every $i\in[n]$, $x\in\mathbb{R}^d$, and $u\in\mathbb{S}_d$,
\begin{equation}\label{eq:two_point_bias}
\|\widehat\nabla_u f_i(x)-\nabla_u f_i(x)\|
\leq\frac{dL_i\beta}{2},\qquad
\|\widehat\nabla f_i(x)-\nabla f_i(x)\|^2
\leq\frac{dL_i^2\beta^2}{4}.
\end{equation}
\end{lemma}
\begin{proof}
The fundamental theorem of calculus and $L_i$-smoothness imply
\begin{align*}
\|\widehat\nabla_u f_i(x)-\nabla_u f_i(x)\|
&=\frac d\beta\left|\int_0^\beta
 \langle\nabla f_i(x+tu)-\nabla f_i(x),u\rangle\,dt\right|\\
&\leq\frac d\beta\int_0^\beta
 \|\nabla f_i(x+tu)-\nabla f_i(x)\|\,\|u\|\,dt\\
&\leq\frac d\beta\int_0^\beta L_it\,dt
 =\frac{dL_i\beta}{2}.
\end{align*}
The first inequality uses the triangle and Cauchy--Schwarz inequalities;
the second uses $\|u\|=1$. Applying the same integral bound in each coordinate,
\[
\|\widehat\nabla f_i(x)-\nabla f_i(x)\|^2
=\sum_{j=1}^d\left|
 \frac{f_i(x+\beta e_j)-f_i(x)}{\beta}
 -\langle\nabla f_i(x),e_j\rangle\right|^2
\leq\frac{dL_i^2\beta^2}{4}.
\]
\end{proof}

\begin{lemma}
\label{lemma:bias_2point_uniform_sphere}
For $u\sim\mathcal{U}(\mathbb{S}_d)$ and every $x\in\mathbb{R}^d$,
\[
\left\|\mathbb{E}_u[\widehat\nabla_u f_i(x)]-\nabla f_i(x)\right\|
\leq\beta L_i.
\]
\end{lemma}
\begin{proof}
Since $\mathbb{E}_u[u]=0$, we have
\[
\mathbb{E}_u[\widehat\nabla_u f_i(x)]
=\frac{d}{\beta}\mathbb{E}_u[f_i(x+\beta u)u].
\]
The result follows directly from parts (a) and (b) of
\cite[Lemma 14]{JMLR:v21:19-198}.
\end{proof}

\subsection{Proof of Lemma~\ref{variance_bound}}
\begin{proof}
Fix $k$ and condition on $\mathcal{F}_k$; all $y_i^k$ and $\phi_i^k$ are then
fixed. In this proof, $\mathbb{E}_{i,u}$ denotes expectation for a single
pair drawn from $\mathcal{D}\times\mathcal{U}(\mathbb{S}_d)$.
Since $\mathbb{E}_u[duu^\mathsf{T}]=I_d$, the reference terms cancel:
\begin{align*}
\mathbb{E}\Econd{g^k}{\mathcal{F}_k}
&=\mathbb{E}_{i,u}\left[
 \frac{\widehat\nabla_u f_i(y_i^k)
 -duu^\mathsf{T}\widehat\nabla f_i(\phi_i^k)}{np_i}\right]
 +\frac1n\sum_{i=1}^{n}\widehat\nabla f_i(\phi_i^k)\\
&=\frac1n\sum_{i=1}^{n}\mathbb{E}_u[\widehat\nabla_u f_i(y_i^k)].
\end{align*}
The triangle inequality and Lemma~\ref{lemma:bias_2point_uniform_sphere} give
\begin{equation}\label{eq:bias_proof_end}
\|\mathbb{E}\Econd{g^k}{\mathcal{F}_k}-\bar g^k\|^2
\leq\left(\frac1n\sum_{i=1}^{n}
 \|\mathbb{E}_u[\widehat\nabla_u f_i(y_i^k)]-\nabla f_i(y_i^k)\|\right)^2
\leq\beta^2\bar L^2.
\end{equation}

To control the second moment, introduce the exact directional estimator
\[
\widetilde g^k\coloneqq
\frac1B\sum_{b=1}^B\frac{d u_b^k(u_b^k)^\mathsf{T}}{np_{i_b^k}}
 \bigl(\nabla f_{i_b^k}(y_{i_b^k}^k)-\nabla f_{i_b^k}(\phi_{i_b^k}^k)\bigr)
 +\frac1n\sum_{i=1}^{n}\nabla f_i(\phi_i^k).
\]
Its conditional mean is $\bar g^k$. The $B$ centered summands are
conditionally independent, so their cross inner products have zero
conditional expectation. Consequently,
\begin{align}\label{eq:ideal_variance}
\mathbb{E}\Econd{\|\widetilde g^k-\bar g^k\|^2}{\mathcal{F}_k}
={}&\frac1B\mathbb{E}_{i,u}\left\|
 \frac{duu^\mathsf{T}}{np_i}
 \bigl(\nabla f_i(y_i^k)-\nabla f_i(\phi_i^k)\bigr)\right\|^2
 -\frac1B\left\|\bar g^k-\frac1n\sum_{i=1}^{n}\nabla f_i(\phi_i^k)\right\|^2
 \nonumber\\
\leq{}&\frac dB\sum_{i=1}^{n}\frac{
 \|\nabla f_i(y_i^k)-\nabla f_i(\phi_i^k)\|^2}{n^2p_i}.
\end{align}
The inequality drops a nonnegative term and uses, for every fixed vector $a$,
\begin{equation}\label{eq:projection_moment}
\mathbb{E}_u\|duu^\mathsf{T}a\|^2
=d^2a^\mathsf{T}\mathbb{E}_u[uu^\mathsf{T}]a=d\|a\|^2.
\end{equation}
Since each $f_i$ is convex and $L_i$-smooth, Theorem~2.1.5 in~\cite{nesterov2018lectures} gives
\[
\|\nabla f_i(y_i^k)-\nabla f_i(\phi_i^k)\|^2
\leq 2L_i\bigl(f_i(\phi_i^k)-f_i(y_i^k)
 -\langle\nabla f_i(y_i^k),\phi_i^k-y_i^k\rangle\bigr).
\]
Substituting this bound into \eqref{eq:ideal_variance} and using $p_i=L_i/(n\bar L)$, we obtain
\begin{align}\label{eq:ideal_variance_final}
\mathbb{E}\Econd{\|\widetilde g^k-\bar g^k\|^2}{\mathcal{F}_k}
&\leq\frac{2d}{B}\sum_{i=1}^{n}\frac{L_i}{n^2p_i}
 \bigl(f_i(\phi_i^k)-f_i(y_i^k)
 -\langle\nabla f_i(y_i^k),\phi_i^k-y_i^k\rangle\bigr)\nonumber\\
&=\frac{2d\bar L}{B}D^k.
\end{align}

It remains to bound the finite-difference errors. Define
\[
e_i^k\coloneqq\widehat\nabla f_i(\phi_i^k)-\nabla f_i(\phi_i^k),
\qquad
r_i^k(u)\coloneqq\widehat\nabla_u f_i(y_i^k)-\nabla_u f_i(y_i^k).
\]
Lemma~\ref{lm:finite_difference_errors} and~\eqref{eq:projection_moment} give
\begin{align*}
\mathbb{E}_{i,u}\left\|\frac{r_i^k(u)}{np_i}\right\|^2
&\leq\frac{\beta^2d^2}{4}\sum_{i=1}^{n}\frac{L_i^2}{n^2p_i}
 =\frac{\beta^2d^2\bar L^2}{4},\\
\mathbb{E}_{i,u}\left\|\frac{duu^\mathsf{T}e_i^k}{np_i}\right\|^2
&=d\sum_{i=1}^{n}\frac{\|e_i^k\|^2}{n^2p_i}
 \leq\frac{\beta^2d^2}{4}\sum_{i=1}^{n}\frac{L_i^2}{n^2p_i}
 =\frac{\beta^2d^2\bar L^2}{4},\\
\left\|\frac1n\sum_{i=1}^{n} e_i^k\right\|^2
&\leq\left(\frac1n\sum_{i=1}^{n}\|e_i^k\|\right)^2
 \leq\frac{\beta^2d\bar L^2}{4}.
\end{align*}
The equalities involving $\bar L^2$ use
$\sum_{i=1}^{n} L_i^2/(n^2p_i)=\bar L^2$; the last line uses the triangle inequality.
By the definitions of $g^k$ and $\widetilde g^k$,
\[
g^k-\widetilde g^k
=\frac1B\sum_{b=1}^B\frac{r_{i_b^k}^k(u_b^k)}{np_{i_b^k}}
 -\frac1B\sum_{b=1}^B
  \frac{d u_b^k(u_b^k)^\mathsf{T}e_{i_b^k}^k}{np_{i_b^k}}
 +\frac1n\sum_{i=1}^{n} e_i^k.
\]
Use $\|a+b+c\|^2\leq3(\|a\|^2+\|b\|^2+\|c\|^2)$ and Jensen's
inequality for each sample average, and then apply the preceding bounds:
\begin{align*}
\mathbb{E}\Econd{\|g^k-\widetilde g^k\|^2}{\mathcal{F}_k}
&\leq3\mathbb{E}_{i,u}\left\|\frac{r_i^k(u)}{np_i}\right\|^2
 +3\mathbb{E}_{i,u}\left\|\frac{duu^\mathsf{T}e_i^k}{np_i}\right\|^2
 +3\left\|\frac1n\sum_{i=1}^{n} e_i^k\right\|^2\\
&\leq\beta^2\bar L^2\left(\frac{3d^2}{2}+\frac{3d}{4}\right).
\end{align*}
Finally, $\|a+b\|^2\leq2\|a\|^2+2\|b\|^2$,
\eqref{eq:ideal_variance_final}, and $3d^2+3d/2\leq5d^2$ for $d\geq1$ imply
\begin{align*}
\mathbb{E}\Econd{\|g^k-\bar g^k\|^2}{\mathcal{F}_k}
&\leq2\mathbb{E}\Econd{\|\widetilde g^k-\bar g^k\|^2}{\mathcal{F}_k}
 +2\mathbb{E}\Econd{\|g^k-\widetilde g^k\|^2}{\mathcal{F}_k}\\
&\leq\frac{4d\bar L}{B}D^k
 +\beta^2\bar L^2\left(3d^2+\frac{3d}{2}\right)\\
&\leq\frac{4d\bar L}{B}D^k+5\beta^2\bar L^2d^2.
\end{align*}
Together with~\eqref{eq:bias_proof_end}, this proves both assertions.
\end{proof}

\subsection{Proof of Lemma~\ref{lm:descent}}
\begin{proof}
The identity $z_i^{k+1}-y_i^k=\theta(x^{k+1}-x^k)$ gives
\begin{align*}
\langle g^k,x^k-x^{k+1}\rangle
={}&\langle g^k-\bar g^k,x^k-x^{k+1}\rangle
 -\frac1{n\theta}\sum_{i=1}^{n}
 \langle\nabla f_i(y_i^k),z_i^{k+1}-y_i^k\rangle.
\end{align*}
Young's inequality bounds the first term by
\[
\langle g^k-\bar g^k,x^k-x^{k+1}\rangle
\leq\frac{\|g^k-\bar g^k\|^2}{2M\bar L\theta}
 +\frac{M\bar L\theta}{2}\|x^k-x^{k+1}\|^2.
\]
For each term in the sum, $L_i$-smoothness gives
\begin{align*}
-\langle\nabla f_i(y_i^k),z_i^{k+1}-y_i^k\rangle
&\leq f_i(y_i^k)-f_i(z_i^{k+1})
 +\frac{L_i}{2}\|z_i^{k+1}-y_i^k\|^2\\*
&=f_i(y_i^k)-f_i(z_i^{k+1})
 +\frac{L_i\theta^2}{2}\|x^{k+1}-x^k\|^2.
\end{align*}
Substitution into the identity and $n^{-1}\sum_{i=1}^{n} L_i=\bar L$ yield
\begin{align*}
\langle g^k,x^k-x^{k+1}\rangle
\leq{}&\frac{\|g^k-\bar g^k\|^2}{2M\bar L\theta}
 +\frac{(M+1)\bar L\theta}{2}\|x^k-x^{k+1}\|^2\\
&+\frac1{n\theta}\sum_{i=1}^{n}\bigl(f_i(y_i^k)-f_i(z_i^{k+1})\bigr).
\end{align*}
\end{proof}

\subsection{Proof of Lemma~\ref{lm:prox_conv}}
\begin{proof}
Proximal optimality supplies
\[
\frac{x^k-x^{k+1}}\eta-g^k\in\partial\psi(x^{k+1}).
\]
Strong convexity of $\psi$ at $x^{k+1}$ therefore implies
\begin{align*}
\langle g^k,x^{k+1}-u\rangle
&\leq\frac1\eta\langle x^k-x^{k+1},x^{k+1}-u\rangle
 +\psi(u)-\psi(x^{k+1})-\frac\mu2\|x^{k+1}-u\|^2\\
&=-\frac1{2\eta}\|x^{k+1}-x^k\|^2
 +\frac1{2\eta}\|x^k-u\|^2
 -\frac{1+\eta\mu}{2\eta}\|x^{k+1}-u\|^2
 +\psi(u)-\psi(x^{k+1}),
\end{align*}
where the equality uses
$2\langle a-b,b-c\rangle=\|a-c\|^2-\|a-b\|^2-\|b-c\|^2$.
\end{proof}

\subsection{Proof of Lemma~\ref{lm:memory_output}}
\begin{proof}
Optimality of $x^\ast$ gives a common subgradient
\[
v^\ast\coloneqq-\nabla f(x^\ast)\in\partial\psi(x^\ast),\qquad
h_i\coloneqq\nabla f_i(x^\ast)+v^\ast\in\partial F_i(x^\ast),
\qquad\frac1n\sum_{i=1}^{n} h_i=0.
\]
Define the centered gaps, for $v\in\operatorname{dom}\psi$,
\begin{align*}
D_{f_i}(v)&\coloneqq f_i(v)-f_i(x^\ast)
 -\langle\nabla f_i(x^\ast),v-x^\ast\rangle,\\
D_\psi(v)&\coloneqq\psi(v)-\psi(x^\ast)-\langle v^\ast,v-x^\ast\rangle,\\
D_i(v)&\coloneqq F_i(v)-F_i(x^\ast)-\langle h_i,v-x^\ast\rangle
 =D_{f_i}(v)+D_\psi(v).
\end{align*}
Convexity of $f_i$ and strong convexity of $\psi$ give
\begin{equation}\label{eq:centered_gap_bounds}
D_{f_i}(v)\geq0,\qquad
D_\psi(v)\geq\frac\mu2\|v-x^\ast\|^2,\qquad
D_i(v)\geq D_\psi(v)\geq0.
\end{equation}

We next establish the cancellation of the linear corrections. Set
\[
a_k\coloneqq\frac1n\sum_{i=1}^{n}\mathbb{E}\langle h_i,z_i^k-x^\ast\rangle,
\qquad
b_k\coloneqq\frac1n\sum_{i=1}^{n}\mathbb{E}\langle h_i,\phi_i^k-x^\ast\rangle.
\]
The common initialization gives
$a_0=b_0=\langle n^{-1}\sum_{i=1}^{n} h_i,x^0-x^\ast\rangle=0$.
Using~\eqref{eq:z_rule}, $\sum_{i=1}^{n} h_i=0$, and the conditional refresh identity
$\mathbb{E}\Econd{\phi_i^{k+1}}{\mathcal{F}_k}=(1-p/n)\phi_i^k+(p/n)z_i^k$, we obtain
\begin{align*}
a_{k+1}
&=\theta\mathbb{E}\left\langle\frac1n\sum_{i=1}^{n} h_i,x^{k+1}-x^\ast\right\rangle
 +\frac12 b_k+\left(\frac12-\theta\right)a_k\\
&=\frac12 b_k+\left(\frac12-\theta\right)a_k,\\
b_{k+1}
&=\frac1n\sum_{i=1}^{n}\mathbb{E}\left\langle h_i,
 \left(1-\frac pn\right)(\phi_i^k-x^\ast)+\frac pn(z_i^k-x^\ast)\right\rangle\\
&=\left(1-\frac pn\right)b_k+\frac pn a_k.
\end{align*}
The expression for $b_{k+1}$ uses total expectation. Induction now gives
$a_k=b_k=0$ for every $k$. Since $n^{-1}\sum_{i=1}^{n} F_i(x^\ast)=F^\ast$,
\begin{align}\label{eq:memory_nonnegative}
\theta\mathbb{E}[\mathcal{Z}^k]
&=\frac1n\sum_{i=1}^{n}\mathbb{E}[D_i(z_i^k)]+a_k
 =\frac1n\sum_{i=1}^{n}\mathbb{E}[D_i(z_i^k)]\geq0,\nonumber\\
\frac{2p\theta}{(1+\theta)n}\mathbb{E}[\mathcal{W}^k]
&=\frac1n\sum_{i=1}^{n}\mathbb{E}[D_i(\phi_i^k)]+b_k
 =\frac1n\sum_{i=1}^{n}\mathbb{E}[D_i(\phi_i^k)]\geq0.
\end{align}
The inequalities follow from~\eqref{eq:centered_gap_bounds}.

\begin{samepage}
Finally, let
$D_f(v)=f(v)-f(x^\ast)-\langle\nabla f(x^\ast),v-x^\ast\rangle$.
Then $F(v)-F^\ast=D_f(v)+D_\psi(v)$. We have
\begin{align*}
D_\psi(w^k)&\leq\frac1n\sum_{i=1}^{n} D_\psi(z_i^k)
 \leq\frac1n\sum_{i=1}^{n} D_i(z_i^k),\\*
D_f(w^k)&\leq\frac{\bar L}{2}\|w^k-x^\ast\|^2
 \leq\frac{\bar L}{2n}\sum_{i=1}^{n}\|z_i^k-x^\ast\|^2
 \leq\frac{\bar L}{\mu n}\sum_{i=1}^{n} D_i(z_i^k).
\end{align*}
The first line uses convexity of $D_\psi$ and~\eqref{eq:centered_gap_bounds}.
The second uses $\bar L$-smoothness of $f$ at $x^\ast$, Jensen's inequality
for the squared norm, and~\eqref{eq:centered_gap_bounds}, respectively.
Adding these bounds and taking expectations, then using
\eqref{eq:memory_nonnegative}, $\mathcal{X}^k\geq0$, and
$\mathbb{E}[\mathcal{W}^k]\geq0$, proves
\begin{align*}
\mathbb{E}[F(w^k)-F^\ast]
&\leq\left(1+\frac{\bar L}{\mu}\right)
 \frac1n\sum_{i=1}^{n}\mathbb{E}[D_i(z_i^k)]\\
&=\left(1+\frac{\bar L}{\mu}\right)\theta\,
 \mathbb{E}[\mathcal{Z}^k]
\leq\left(1+\frac{\bar L}{\mu}\right)\theta\,
 \mathbb{E}[\Psi^k].
\end{align*}
\end{samepage}
\end{proof}